\documentclass[11pt]{amsart}

\usepackage{amsmath,amssymb,amsthm,mathtools}
\usepackage{booktabs}
\usepackage[margin=1.2in]{geometry}
\usepackage{enumitem}
\usepackage[colorlinks=true, linkcolor=blue, citecolor=blue, urlcolor=blue]{hyperref}

\newtheorem{theorem}{Theorem}[section]

\theoremstyle{definition}

\newtheorem{observation}[theorem]{Observation}

\theoremstyle{remark}

\numberwithin{equation}{section}

\newcommand{\dd}{\delta}
\newcommand{\N}{\mathbb{N}}
\newcommand{\Z}{\mathbb{Z}}
\newcommand{\R}{\mathbb{R}}

\DeclareMathOperator{\dens}{dens}

\DeclareMathOperator{\Med}{Med}
\hypersetup{pdftitle={Zero is a common median of the sum-of-digits measures only in base b=2},
  pdfauthor={Dawid Tar{\l}owski},pdfsubject={Sum-of-digits measures in integer bases}}

\begin{document}

\title[A common median for the sum-of-digits measures]{Cusick's Sum-of-Digits Inequality  Characterizes Base Two}
\author{Dawid Tar{\l}owski}
\address{Instytut Matematyki, Wydzia{\l} Matematyki i Informatyki,
  Uniwersytet Jagiello\'nski, ul.\ {\L}ojasiewicza 6,
  30-348 Krak\'ow, Poland}
\email{dawid.tarlowski@uj.edu.pl, dawid.tarlowski@gmail.com}

\begin{abstract}
In this short paper we note that base $b=2$ is the only integer base for which the addition of any constant $t\in\mathbb{N}$ to a natural number  weakly  increases the sum of digits for most natural numbers (in the sense that the asymptotic density of such numbers is at least $\frac12)$. More precisely, let $s_b(n)$ denote the sum of digits in the base $b$ representation of an integer $n$, and let $\mu^{(b)}_t$ be the probability measure on $\mathbb{Z}$ given by the densities: $ \mu_t^{(b)}(\{d\})=\lim\limits_{N\to\infty}\frac1N |\{0\le n<N:s_b(n+t)-s_b(n)=d\}|.$
We have 
\[
 \bigl(\mu_t^{(b)}(\N)\ge\tfrac12\ \text{for every }t\ge1\bigr)
 \quad\iff\quad b=2 ,
\] and thus the direct analogy of the recently solved Cusick conjecture does not hold true for any base grater than $2$.
\end{abstract}

\maketitle

\section{Introduction}\label{sec:intro}

We will write $\N=\{0,1,2,\ldots\}$ and $\N^+=\{1,2,\ldots\}$. Fix an integer base $b\ge2$. Given  the base $b$ expansion of a natural number
$$n=\sum_{j=0}^{\ell}n_jb^j, \mbox{ where } n_j\in\{0,\ldots,b-1\},$$ the sum of digits function $s_b$ is given by
 $$s_b(n)=\sum_{j=0}^{\ell}n_j.$$ For $t\in\N$, let us write
$$\Delta^{(b)}_t(n):=s_b(n+t)-s_b(n).$$
 Given $t\in\N$, the $\mu^{(b)}_t$ will denote the probability measure on $\Z$ defined by the asymptotic densities of the level sets of $\Delta^{(b)}_t$:
\begin{equation}\label{eq:density}
 \mu_t^{(b)}(d)=\dens\{n\in\N:\Delta^{(b)}_t(n)=d\},
\end{equation}
where the asymptotic density of a set $A\subseteq\N$, whenever exists,  is given by
\[
 \dens A=\lim_{N\to\infty}\frac{|A\cap\{0,\ldots,N-1\}|}{N}.
\]
 It is well known that measures $\mu_t^{(b)}$ are well defined probability measures, \cite{Besineau}, \cite{MSS}, \cite{HostenJanvresseRue}, and it is rather easy to show that they have mean zero:
$$E[\mu_t^{(b)}]:=\sum\limits_{d\in\Z}d\cdot\mu^{(b)}_t(d)=0,\ \mbox{ for } b\geq2,\ t\in\N.$$ 
At the same time, the median analysis of measures $\mu^{(b)}_t$ is  not straightforward. Recall that a number $m\in\R$ is a \emph{median} of a probability measure $\mu$ on $\Z$
iff 

$$\mu((-\infty,m])\ge\tfrac12\mbox{ and }\mu([m,\infty))\ge\tfrac12.$$
 The set of medians for a given measure will be denoted by 
\[
\operatorname{Med}(\mu)
= \{m \in \mathbb{R} \colon m \text{ is a median of } \mu\}.
\]

  \ \  A median related problem is the recently solved  Cusick conjecture, \cite{DKS,SpiegelhoferWallnerBinaryDigits,SobolewskiSpiegelhofer,Tarlowski,Cheng}, which states that: 
\begin{equation}\label{CC}
\mu^{(2)}_t{(\N)}> \frac12 \mbox{ for any }t\in\N^+.
\end{equation}

In \cite{Tarlowski}, the problem \eqref{CC} was expressed as the special case of a more general conjecture about the asymmetric growth of the binary trees associated with the measures $\mu_t^{(2)}$. Next, \cite{Cheng} has provided the combinatorial description of the binary trees from \cite{Tarlowski} in terms of principal subsequence ideals, and solved the problem. The new framework has led to two independent proofs - \cite{LiuLuoXie,CusickTuDeng}-  of Tu Deng Conjecture, the problem that gave rise to Cusick’s question, \cite{CusickLiStanica,DKS}; see also \cite{TDHA}.

In consequence of recent developments, the base $b=2$ is well understood in the median context, \cite{Cheng}, \cite{TarlowskiEquality}, namely, it is established that we have:
\begin{equation}\label{mb2}
\mu^{(2)}_t{(\N)}> \frac12 \mbox{ and }\mu^{(2)}_t{(-\N)}\geq\frac12,  t\in\N^+.
\end{equation}

The strict inequality \eqref{CC} has a rather simple interpretation: for any constant $t\in\N^+$, the binary sum of digits in the binary representation of a natural number, more often than not, weakly increases when $t$ is added. This paper is motived by the  observation that the property \eqref{CC} does not hold for any base $b>2$, see below
%\begin{theorem}\label{thm:main}
%Fix an integer $b\ge2$. The following conditions are equivalent:
%\begin{enumerate}
%\item $b=2$,
%\item  $0\in\bigcap\limits_{t\ge1}\Med(\mu^{(b)}_t)$,
%\item $\mu_t^{(b)}(\N)\ge\tfrac12\ \text{for every }t\ge1$.
%\end{enumerate}
%Furthermore, in each base $b\geq 3$, the sequence $(\mu_t^{(b)}(\N))_{t\ge1}$ has infinitely many
%terms strictly below $\tfrac12$ and infinitely many strictly above it. In case $b=2$, we have $\mu_t(\N)>\frac12$ for any $t\in\N^+$, by \eqref{CC}.
%
%\end{theorem}
\begin{theorem}\label{thm:main}
 In each base $b\geq 3$, the sequence $(\mu_t^{(b)}(\N))_{t\ge1}$ has infinitely many
terms strictly below $\tfrac12$, and infinitely many strictly above $\frac12$.
\end{theorem}
 In conclusion, by \eqref{mb2},  the following conditions are equivalent:
\begin{enumerate}
\item $b=2$,
\item  $\bigcap\limits_{t\ge1}\Med(\mu^{(b)}_t)\neq\varnothing$.
\end{enumerate}
 Indeed, equation \eqref{mb2} implies that  $0\in \operatorname{Med}(\mu_t^{(2)})\mbox{ for any } t\in\N^+$, and by Theorem \ref{thm:main} there is no common median in higher bases. The nontrivial part of Theorem \ref{thm:main} is: given the base $b\geq3$, find some $t\in\N^+$ with  $\mu_t^{(b)}(\N)<\frac12$. The rest of the theorem immediately follows from: $\mu_{bt}=\mu_t, t\geq1,$ and from:
$$\mu_1^{(b)}(1)=\frac{b-1}{b}, b\ge2,$$   

see the next section for the necessary details.

\section{The recurrences}\label{sec:digits}

Fix a base $b\ge2$ so we will write 
$$\mu_t=\mu_t^{(b)}\mbox{ and }\Delta_t=\Delta_t^{(b)}.$$  Given $k\in\Z$, the $\dd_k$ will denote a Dirac measure, the unit mass at $k\in\Z$. For $t\in\N$
and $x\in\Z$, put
\[
 H_t(x)=\mu_t([x,\infty)),\qquad c_t^{(b)}=H_t(0)=\mu_t(\N).
\] The family of measures $\{\mu_{t}\}_{t\in\N}$ may be constructed recursively, \cite{Besineau},\cite{HostenJanvresseRue}, see also \cite{DKS,SZSZ}. We have $\mu_0=\dd_0$, and
\begin{equation}\label{eq:one}
 \mu_1=\sum_{j\ge0}\frac{b-1}{b^{j+1}}\,\dd_{\,1-(b-1)j}\ .
\end{equation}
Next, for $t\in\N$, $0\le r_0<b$ and $d\in\Z$,  the following linear recursion is satisfied:
\begin{equation}\label{eq:digit}
 \mu_{tb+r_0}(d)=\frac{b-r_0}{b}\,\mu_t(d-r_0)
                    +\frac{r_0}{b}\,\mu_{t+1}(d+b-r_0).
\end{equation}
By \eqref{eq:digit}, measures $\mu_0$ and $\mu_1$ determine all further measures. In particular, taking $r_0=0$ gives $\mu_{bt}=\mu_t$. Additionally, \eqref{eq:digit} shows how the mean-zero property
is inherited by each subsequent measure. %Below we present the sketch of the proof.

Now, we will establish the recurrences for 
$$c_t^{(b)}=\mu_t(\N)=H_t(0).$$
 We have 
$$H_t(x)=\dens\{n\in\N:\Delta_t(n)\ge x\}$$
where, by $\Delta_t(n)\le s_b(t)$, for an integer $x\leq s_b(t)$,
$$\{n\colon \Delta_t(n)\ge x\}=\bigcup\limits_{k=x}^{s_b{(t)}}\{n\colon \Delta_t(n)=k\}.$$

From \eqref{eq:density} and \eqref{eq:digit}, by the above, we get
\begin{equation}\label{eq:tails}
 H_{tb+r_0}(x)=\frac{b-r_0}{b}H_t(x-r_0)
                   +\frac{r_0}{b}H_{t+1}(x+b-r_0).
\end{equation}
Above, $H_0(x)=\mathbf{1}_{\{x\le0\}}$, by $\mu_0=\dd_0$. For $t=1$, we get 
\begin{equation}\label{eq:tailone}
 H_1(x)=\sum\limits_{d=x}^{+\infty}\mu_1(d)=
 \begin{cases}
  1-b^{-1-\lfloor(1-x)/(b-1)\rfloor},&x\le1,\\
  0,&x>1.
 \end{cases}
\end{equation}

For $1\le m<b$, take $t=0$ and $r_0=m$ in
\eqref{eq:tails}. This gives:
\begin{equation}\label{eq:onedigittail}
 H_m(x)=\frac{b-m}{b}\,\mathbf{1}_{\{x\le m\}}
                 +\frac{m}{b}\,H_1(x+b-m),\ 1\le m<b.
\end{equation}
At $x=0$, we have $H_1(x+b-m)=0$ for $m\le b-2$. For $m=b-1$, by $H_1(1)=(b-1)/b$, we get
\begin{equation}\label{eq:onedigit}
 c_m^{(b)}=
 \begin{cases}
 (b-m)/b,&1\le m\le b-2,\\
 1-(b-1)/b^2,&m=b-1 .
 \end{cases}
\end{equation}

%\begin{example}\label{ex:median}
%In base two, $\mu^{(2)}_1(1)=\tfrac12$ and $\mu^{(2)}_1(0)=\tfrac14$. In consequence,
%$c_1^{(2)}=\tfrac34$ and $\Med(\mu_1)=[0,1]$.
%If $b\ge3$, then $\mu_1(1)=(b-1)/b>\tfrac12$. Hence
%$\Med(\mu_1)=\{1\}$, although $c_1^{(b)}>\tfrac12$. 
%\end{example}

\section{Proof of Theorem~\ref{thm:main}}\label{sec:examples}

%For $b=2$ and every $t\in\N^+$ we have
%\begin{equation}\label{eq:binary}
% \mu_t^{(2)}((0,\infty))\le\tfrac12
%       <\mu_t^{(2)}([0,\infty)).
%\end{equation}
%The strict inequality is Cheng's theorem \cite[Theorem~1.1]{Cheng}.
%Spiegelhofer and Wallner \cite[Proposition~5]{SpiegelhoferWallnerTuDeng}
%deduced the weak inequality from the Tu--Deng conjecture, subsequently
%proved by Liu, Luo and Xie \cite{LiuLuoXie} and by Cusick
%\cite[Theorem~8.4]{CusickTuDeng}.
%The weak inequality gives $\mu_t^{(2)}((-\infty,0])\ge\tfrac12$
%by complementation. Thus $0$ is a median of every $\mu_t^{(2)}$.

\begin{proof}[Proof of Theorem~\ref{thm:main}]
For any $b\ge3$,  by \eqref{eq:onedigit}, for $t=1$ we have $c_1^{(b)}=(b-1)/b>\tfrac12$. For the opposite inequality, assume first that $b\geq5$, and note that for $t=b-2$, \eqref{eq:onedigit} gives $c_{b-2}^{(b)}=2/b<\tfrac12$. Indeed, only the units digits $0$ and $1$ give a nonnegative increment when $b-2$ is added.

In base $b=4$ we will consider $t=11$. By \eqref{eq:onedigittail}, for $x=-3$ and $m=2$,
$$H_2(-3)=\tfrac12+\tfrac12 H_1(-1)=\tfrac78$$ and, for $x=1$ and $m=3$,
$$H_3(1)=\tfrac14+\tfrac34 H_1(2)=\tfrac14.$$ Thus, for $t=11=2\cdot4+3$, by \eqref{eq:tails}, we get
\begin{equation}\label{eq:four}
 c_{11}^{(4)}=\tfrac14 H_2(-3)+\tfrac34 H_3(1)
              =\tfrac{13}{32}<\tfrac12.
\end{equation}

In base $b=3$ take $t=23=7\cdot3+2$. Here $H_3=H_1$ and
\eqref{eq:onedigittail} gives $H_2(-3)=25/27$ and $H_2(-1)=7/9$.
Writing $7=2\cdot3+1$ and $8=2\cdot3+2$ in \eqref{eq:tails}, we find
\[
 H_7(-2)=\tfrac23 H_2(-3)+\tfrac13 H_1(0)=\tfrac{68}{81},\qquad
 H_8(1)=\tfrac13 H_2(-1)+\tfrac23 H_1(2)=\tfrac7{27}.
\]
One more application of \eqref{eq:tails} gives
\begin{equation}\label{eq:three}
 c_{23}^{(3)}=\tfrac13 H_7(-2)+\tfrac23 H_8(1)
              =\tfrac{110}{243}<\tfrac12 .
\end{equation}
The identity: $\mu_{t\cdot b}^{(b)}=\mu_t^{(b)}$, $b\geq 2$, $t\geq1$, finishes the proof.
%In every base $b\ge3$ we now have $c_\ell^{(b)}<\tfrac12<c_1^{(b)}$.
%Since $\mu_{bt}=\mu_t$, the shifts $b^k\ell$ and $b^k$ give the
%respective strict inequalities for every $k\in\N$. Moreover,
%$\mu_\ell^{(b)}([0,\infty))<\tfrac12$ excludes $0$ from
%$\Med(\mu_\ell^{(b)})$. Together with \eqref{eq:binary} this proves
%the theorem.
\end{proof}

\section{The least shifts and equality at one half}\label{sec:first}

Now we will examine  which shifts $n \mapsto n+t$ break the strict inequality $\mu^{(b)}_t(\N)>\frac12$ first, depending on the base $b$. Let
\[
 T_{\le}(b)=\min\{t\ge1:c_t^{(b)}\le\tfrac12\},\qquad
 T_{<}(b)=\min\{t\ge1:c_t^{(b)}<\tfrac12\},
\]
where $\min\varnothing=\infty$. The distinction matters already in
base four, since $c_2^{(4)}=\tfrac12$.

\begin{theorem}\label{thm:first}
For every integer base $b\ge2$ the least shifts are given by
\[
 \begin{array}{c@{\qquad}cc}
 \toprule
 b&T_{\le}(b)&T_{<}(b)\\
 \midrule
 2&\infty&\infty\\
 3&23&23\\
 4&2&11\\
 b\ge5&\lceil b/2\rceil&\lfloor b/2\rfloor+1\\
 \bottomrule
 \end{array}
\]
\end{theorem}
\begin{proof}
For $b=2$,  $c_t^{(2)}>\tfrac12$ for every $t\ge1$, and thus we put $T_{\le}(2)=T_{<}(2):=\infty$.

The case  $b\ge5$ follows from: $c_t^{(b)}=1-t/b$, for $1\le t\le b-2$.\\
The remaing cases $b=3$ and $b=4$ may be examined numerically, with use of the recurrences from the previous chatper. We have:
\[
\renewcommand{\arraystretch}{1.2}
\begin{array}{c@{\quad}rrrrrrrrr}
\toprule
t & 1 & 2 & 4 & 5 & 7 & 8 & 10 & 11 & \\
c_t^{(3)}
  & \tfrac{2}{3}   & \tfrac{7}{9}   & \tfrac{19}{27} & \tfrac{14}{27}
  & \tfrac{14}{27} & \tfrac{61}{81} & \tfrac{20}{27} & \tfrac{16}{27} & \\
\midrule
t & 13 & 14 & 16 & 17 & 19 & 20 & 22 & 23 & \\
c_t^{(3)}
  & \tfrac{44}{81} & \tfrac{157}{243} & \tfrac{163}{243} & \tfrac{122}{243}
  & \tfrac{16}{27} & \tfrac{53}{81}   & \tfrac{157}{243} & \tfrac{110}{243} & \\
\midrule
t & 1 & 2 & 3 & 5 & 6 & 7 & 9 & 10 & 11 \\
c_t^{(4)}
  & \tfrac{3}{4}   & \tfrac{1}{2}   & \tfrac{13}{16} & \tfrac{9}{16}
  & \tfrac{23}{32} & \tfrac{39}{64} & \tfrac{23}{32} & \tfrac{9}{16}
  & \tfrac{13}{32} \\
\bottomrule
\end{array}
\]

In particular, the measures corresponding to the cases: $b=3$, $t=23$, and $b=4$, $t=2$ and $t=11$, are given by:

\begin{align*}
 \mu_{23}^{(3)}
 &= \frac{2}{27}\dd_5+\frac{14}{81}\dd_3+\frac{50}{243}\dd_1
    +\frac{266}{729}\sum_{j=0}^{\infty}3^{-j}\dd_{-1-2j},\\
 \mu_{2}^{(4)}
 &= \frac12\dd_2+\frac38\sum_{j=0}^{\infty}4^{-j}\dd_{-1-3j},\\
 \mu_{11}^{(4)}
 &= \frac18\dd_5+\frac{9}{32}\dd_2
    +\frac{57}{128}\sum_{j=0}^{\infty}4^{-j}\dd_{-1-3j}.
\end{align*}

\end{proof}

We end this paper with the following observation.

\begin{observation}\label{cor:equality}
There exists a positive shift $t$ with $c_t^{(b)}=\tfrac12$ if and
only if $b$ is even and $b\ge4$.
\end{observation}
\begin{proof}
By \eqref{eq:tailone}, $H_1(x)$ belongs to
$\Z[1/b]=\{a/b^j:a\in\Z,\ j\in\N\}$ for every $x\in\Z$. The same
holds for $H_0(x)$, and for any further $H_t(x)$ by induction in
\eqref{eq:tails}. For odd $b$, the identity $a/b^j=\tfrac12$ would
give $2a=b^j$, which is impossible. In base two \eqref{CC} is strict.
It remains to consider even $b\ge4$, for which $m=b/2$, by \eqref{eq:onedigit}, gives  $c_m^{(b)}=\tfrac12$.
\end{proof}


\begin{thebibliography}{99}

\bibitem{Besineau}
J.~B\'esineau,
\emph{Ind\'ependance statistique d'ensembles li\'es \`a la fonction ``somme
des chiffres''},
\href{https://doi.org/10.4064/aa-20-4-401-416}{Acta Arith.} \textbf{20} (1972), 401--416.

\bibitem{Cheng}
K.~Cheng,
\emph{A first-exit proof of Cusick's sum-of-digits conjecture},
\href{https://arxiv.org/abs/2606.23398}{arXiv:2606.23398}, 2026.

\bibitem{DKS}
M.~Drmota, M.~Kauers and L.~Spiegelhofer,
\emph{On a conjecture of Cusick concerning the sum of digits of $n$ and
$n+t$},
\href{https://doi.org/10.1137/15M1041857}{SIAM J. Discrete Math.} \textbf{30} (2016), no.~2, 621--649.

\bibitem{HostenJanvresseRue}
Y.~Hosten, \'E.~Janvresse and T.~de la Rue,
\emph{A central limit theorem for the variation of the sum of digits},
\href{https://doi.org/10.1214/22-AIHP1346}{Ann. Inst. H. Poincar\'e Probab. Statist.} \textbf{60} (2024), no.~2,
1125--1149. \href{https://arxiv.org/abs/2111.05030}{arXiv:2111.05030}.

\bibitem{MSS}
J.~F.~Morgenbesser and L.~Spiegelhofer,
\emph{A reverse order property of correlation measures of the
sum-of-digits function},
\href{https://math.colgate.edu/~integers/m47/m47.pdf}{Integers}
\textbf{12} (2012), Paper~A47.


\bibitem{SZSZ}
M.~Schneider and R.~Schneider,
\emph{Digit sums and generating functions},
\href{https://doi.org/10.1007/s11139-019-00193-6}{Ramanujan J.}
\textbf{52} (2020), no.~2, 291--302.

\bibitem{SpiegelhoferWallnerBinaryDigits}
L.~Spiegelhofer and M.~Wallner,
\emph{The binary digits of $n+t$},
\href{https://doi.org/10.2422/2036-2145.202105_069}{Ann. Sc. Norm. Super. Pisa Cl. Sci.}
(5) \textbf{24} (2023), no.~1, 1--31.

\bibitem{SobolewskiSpiegelhofer}
B.~Sobolewski and L.~Spiegelhofer,
\emph{Decomposing the sum-of-digits correlation measure},
\href{https://doi.org/10.1016/j.jnt.2025.09.011}{J. Number Theory}
\textbf{280} (2026), 702--736.

\bibitem{TDHA}
L.~Spiegelhofer and M.~Wallner,
\emph{The Tu--Deng conjecture holds almost surely},
\href{https://doi.org/10.37236/7178}{Electron. J. Combin.}
\textbf{26} (2019), no.~1, Paper~P1.28.

\bibitem{LiuLuoXie}
R.~Liu, H.~Luo and T.~Xie,
\emph{A complete proof for Tu--Deng conjecture},
\href{https://arxiv.org/abs/2608.05187}{arXiv:2608.05187}, 2026.

\bibitem{CusickLiStanica}
T.~W.~Cusick, Y.~Li and P.~St\u{a}nic\u{a},
\emph{On a combinatorial conjecture},
\href{https://doi.org/10.1515/integ.2011.017}{Integers}
\textbf{11} (2011), Paper~A17, 185--203.

\bibitem{CusickTuDeng}
T.~W.~Cusick,
\emph{Proof of the Tu--Deng conjecture},
\href{https://arxiv.org/abs/2608.14821}{arXiv:2608.14821}, 2026.

\bibitem{Tarlowski}
D.~Tar{\l}owski,
\emph{On the sum-of-digits measures and Cusick's conjecture
via stopped random walks},
\href{https://arxiv.org/abs/2605.08624}{arXiv:2605.08624}, 2026.

\bibitem{TarlowskiEquality}
D.~Tar{\l}owski,
\emph{The equality cases $P_t(\mathbb{N})=\tfrac{1}{2}$
for the deconvolved sum-of-digits measures},
\href{https://arxiv.org/abs/2608.24948}{arXiv:2608.24948}, 2026.

\end{thebibliography}
\end{document}